\documentclass[12pt]{article}
\usepackage{fullpage}
\usepackage{amsmath,amssymb,amsthm}
\usepackage{xcolor}
\usepackage{pict2e}
\definecolor{webgreen}{rgb}{0,.5,0}
\definecolor{webbrown}{rgb}{.6,0,0}
\usepackage[colorlinks=true,linkcolor=webgreen,filecolor=webbrown,
            citecolor=webgreen]{hyperref}

\theoremstyle{plain}
\newtheorem{theorem}{Theorem}
\newtheorem{corollary}[theorem]{Corollary}
\newtheorem{lemma}[theorem]{Lemma}

\theoremstyle{definition}

\DeclareMathOperator{\per}{per}
\newcommand{\word}[1]{\mathtt{#1}}
\newcommand{\eps}{\varepsilon}
\newcommand{\Rn}{\mathcal{R}}
\newcommand{\full}{\mathcal{R}_k^{\mathrm{all}}}
\newcommand{\Sw}{\mathcal{S}}
\newcommand{\E}{\mathcal{E}}
\newcommand{\Pal}{\text{Pal}}
\newcommand{\cho}{\text{cho}}
\newcommand{\BT}{\mathcal{B}}
\newcommand{\PT}{\mathcal{P}}

\title{Enumeration of rich words}
\author{Daniel Gabri\'c\footnote{Research supported by NSERC grant RGPIN-2026-04863.}\\
School of Computer Science\\
University of Guelph\\
Guelph, ON N1G 2W1, Canada\\
\href{mailto:dgabric@uoguelph.ca}{\texttt{dgabric@uoguelph.ca}}}
\date{}
\hypersetup{pdftitle={Enumeration of rich words}}

\begin{document}
\maketitle

\begin{abstract}
A word of length $n$ is rich if it contains $n$ distinct nonempty palindromes as factors. We prove that the number of binary rich words of length $n$ is $\exp(\Theta(n^{2/3}))$. More generally, let $\Rn_k(n)$ denote the number of rich words of length $n$ over a $k$-letter alphabet. We prove that
\[
      \log \Rn_k(n)=\Theta\bigl(\log(k!)+(k-1)^{1/3}n^{2/3}\bigr)
      \qquad (2\leq k\leq n),
\]
with constants independent of $n$ and $k$. We also show that every finite or infinite rich word over $k$ letters has $O(km^2)$ distinct palindromic factors of length $m$ and $O(km^3)$ distinct factors of that length.
\end{abstract}


\section{Introduction}\label{sec:intro}

A \emph{factor} of a word is a block of consecutive letters. A \emph{palindrome} is a word that reads the same in both directions. How many distinct nonempty palindromes can a word of length $n$ contain? The word $a^n$ contains the $n$ palindromes $a,a^2,\ldots,a^n$. Droubay, Justin, and Pirillo~\cite{Droubay&Justin&Pirillo:2001} observed that $n$ is the maximum. A word attaining the maximum is called \emph{rich}. An infinite word is \emph{rich} if all its finite factors are rich.

To see why $n$ is the maximum, append one letter to a word. Each new palindrome must end at the appended letter. Every proper palindromic suffix of the longest palindromic suffix $u$ is also a prefix of $u$, so it has occurred earlier. Thus each position introduces at most one palindrome. It follows that a finite word is rich if and only if the longest palindromic suffix of each nonempty prefix occurs exactly once in that prefix.

At the 2013 Fields Institute workshop on combinatorics on words, Glen~\cite[Problem~6]{Glen:2013} asked for a formula or an asymptotic estimate for the number $\Rn_k(n)$ of rich words of length $n$ over a $k$-letter alphabet. We determine the order of $\log \Rn_k(n)$ uniformly in $k$. In particular, for the binary alphabet we obtain
\[  \Rn_2(n)=e^{\Theta(n^{2/3})}.\]

Guo, Shallit, and Shur~\cite{Guo&Shallit&Shur:2015,Guo&Shallit&Shur:2016} used integer partitions to obtain the lower bound $\log \Rn_2(n)\ge (2\pi/\sqrt{3})\sqrt{n}-O(\log n)$. They conjectured that $\Rn_2(n)=O((n/g(n))^{\sqrt n})$ for some positive function $g(n)$ tending to infinity~\cite[Conjecture~1]{Guo&Shallit&Shur:2015}. Glass~\cite{Glass:2026} disproved this conjecture by showing that $\log \Rn_2(n)/(\sqrt n\log n)$ is unbounded along a sequence of lengths. Our result gives the order of this quotient for all sufficiently large $n$. We have
\[ \frac{\log \Rn_2(n)}{\sqrt{n}\log n} =\Theta\left(\frac{n^{1/6}}{\log n}\right).\]

For the upper bound, Rukavicka~\cite{Rukavicka:2017} showed that $\Rn_k(n)^{1/n}$ tends to $1$ for every fixed $k$. He later sharpened his estimate on the number of factors in a palindromic factorization~\cite{Rukavicka:2022} and obtained an explicit upper bound involving an iterated logarithm~\cite{Rukavicka:2025}. For other bounds see Vesti~\cite{Vesti:2014}, and for an algorithm to enumerate rich words see Rubinchik and Shur~\cite{Rubinchik&Shur:2018}. Pelantov\'a and Starosta~\cite[Section~3.3]{Pelantova&Starosta:2017} survey the earlier enumeration results.

Let $\full(n)$ denote the number of words counted by $\Rn_k(n)$ in which all $k$ letters occur. All logarithms are natural unless their base is indicated. The constants implicit in the asymptotic estimates are absolute unless otherwise stated.

\begin{theorem}\label{thm:main}
There are absolute constants $\gamma_0,\gamma_1>0$ such that for every $n,k$ with $2\leq k\leq n$, we have
\[
 \gamma_0\bigl(\log(k!)+(k-1)^{1/3}n^{2/3}\bigr)
 \leq \log\full(n)
 \leq \log \Rn_k(n)
 \leq \log(k!)+\gamma_1(k-1)^{1/3}n^{2/3}.
\]
If $n\geq4(k-1)$, then $\log\full(n)\geq \log(k!)+\gamma_0(k-1)^{1/3}n^{2/3}$.
\end{theorem}

How much of this count comes from the choice of letter names? A word using all $k$ letters has exactly $k!$ distinct labellings. Thus $\full(n)/k!$ counts such rich words up to a permutation of the alphabet. For $n\geq4(k-1)$, Theorem~\ref{thm:main} gives
\[
 \log\left(\frac{\full(n)}{k!}\right)
     =\Theta\bigl((k-1)^{1/3}n^{2/3}\bigr).
\]
Some restriction on $n$ is necessary here. When $n=k$, all words using every letter are the same up to a permutation of the alphabet.

Every factor of a rich word is itself rich~\cite{Glen&Justin&etal:2009}. It is therefore natural to ask how many of the $\Rn_k(n)$ rich words of length $n$ can occur as factors of a single rich word. For a finite or infinite word $w$, let $F_w(n)$ denote the number of distinct factors of $w$ of length $n$, and let $P_w(n)$ denote the number of these factors that are palindromes. The functions $F_w(n)$ and $P_w(n)$ are called the \emph{factor complexity} and \emph{palindromic complexity} of $w$, respectively.

For rich words over a fixed finite alphabet, Rukavicka~\cite{Rukavicka:2021} stated quasipolynomial upper bounds on both $P_w(n)$ and $F_w(n)$. The proof of the upper bound in Theorem~\ref{thm:main} also yields polynomial bounds. In Corollary~\ref{cor:complexity} we show that for every finite or infinite rich word $w$ over a $k$-letter alphabet,
\[  P_w(n)=O(kn^2)\qquad\text{and}\qquad F_w(n)=O(kn^3).\]

The paper is structured as follows. In Section~\ref{sec:outline} we explain the ideas behind the proof of Theorem~\ref{thm:main}. In Section~\ref{sec:lower} we prove the lower bound on $\log \Rn_k(n)$. In Section~\ref{sec:switch} we count the ways in which a palindrome of bounded length and least period can occur between two distinct letters in a rich word. In Section~\ref{sec:interlude} we provide new estimates for the factor and palindromic complexity of finite and infinite rich words. Finally in Section~\ref{sec:encoding} we prove the upper bound on $\log \Rn_k(n)$.

\section{Ideas behind the proof}\label{sec:outline}

\subsection{Lower bound}
How can we join two binary rich words $x$ and $y$? Simply concatenating them need not preserve richness. Each palindrome common to $x$ and $y$ is counted only once in $xy$, so we need new palindromes crossing the boundary to make up for these repetitions.

Our idea is to make all the common palindromes alternating. We replace each $1$ in $x$ by $01$ and each $0$ in $y$ by $01$, and concatenate the two images. The first image contains no $11$ and the second contains no $00$, so any palindrome common to both must be alternating.

\begin{figure}[htbp]
\centering
\begingroup
\setlength{\unitlength}{1pt}
\begin{picture}(230,76)(-11,-13)
  \small
  \put(48,56){\makebox(0,0){Left word $x$}}
  \put(160,56){\makebox(0,0){Right word $y$}}
  % An input letter is centred above its image. Short strokes show
  % which output positions it supplies.
  \newcommand{\singleimage}[2]{%
    \put(#1,39){\makebox(0,0){$\word{#2}$}}%
    \put(#1,25){\line(0,1){7}}}
  \newcommand{\doubleimage}[2]{%
    \put(#1,39){\makebox(0,0){$\word{#2}$}}%
    \put(#1,32){\qbezier(0,0)(-3.5,-3.5)(-7,-7)}%
    \put(#1,32){\qbezier(0,0)(3.5,-3.5)(7,-7)}}
  \thinlines
  \singleimage{8}{0}\singleimage{24}{0}
  \doubleimage{48}{1}\doubleimage{80}{1}
  \doubleimage{128}{0}\singleimage{152}{1}
  \doubleimage{176}{0}\singleimage{200}{1}
  \newcommand{\outputletter}[2]{\put(#1,18){\makebox(0,0){$\word{#2}$}}}
  \outputletter{8}{0}\outputletter{24}{0}
  \outputletter{40}{0}\outputletter{56}{1}
  \outputletter{72}{0}\outputletter{88}{1}
  \outputletter{120}{0}\outputletter{136}{1}
  \outputletter{152}{1}\outputletter{168}{0}
  \outputletter{184}{1}\outputletter{200}{1}
  % The vertical mark separates the two images. The bracket straddles it.
  \put(104,13){\line(0,1){10}}
  \put(36,6){\line(0,1){4}}\put(36,6){\line(1,0){104}}%
  \put(140,6){\line(0,1){4}}
  \put(88,-4){\makebox(0,0){Alternating block}}
\end{picture}
\endgroup
\caption{The result of concatenating the images of $x=\word{0011}$ and $y=\word{0101}$ under the two substitutions defined above. The bracket marks the block $(01)^3$.}
\label{fig:binary-join}
\end{figure}
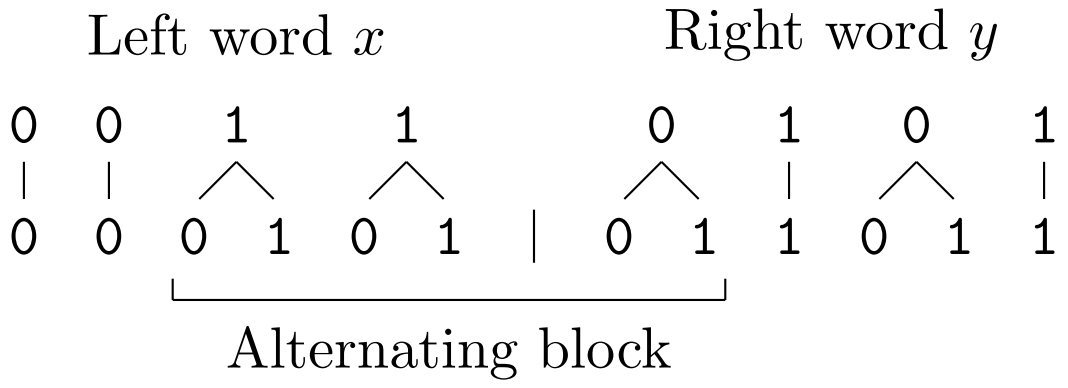

A \emph{run} is a maximal block of equal letters. We choose $x$ and $y$ to begin with a longest run of zeroes and end with a longest run of ones. The substitutions turn the last run of $x$ and the first run of $y$ into one long alternating block, as in Figure~\ref{fig:binary-join}. This block supplies enough new palindromes to preserve richness. The resulting word satisfies the same run conditions, so we can repeat the construction.

We arrange the joins in a binary tree. At each leaf we choose either $\word{0011}$ or $\word{0101}$, and at each internal vertex we join the words at its two children. Since the two words available at a leaf have the same letter counts, the tree determines where to split the word at every join. We can therefore recover all the choices from the word at the root.

We choose the shape of the tree so that its leaves contribute comparable numbers of letters to the final word. For each integer $m_*\geq2$, we construct a tree with $\Theta(m_*^2)$ leaves, each contributing $\Theta(m_*)$ letters. Thus the number of independent choices grows quadratically in $m_*$, while the length grows cubically. This accounts for the exponent $2/3$.

For alphabets of size $k\geq 3$, provided $n\geq 4(k-1)$, we concatenate $k-1$ such words of nearly equal lengths over the alphabets $\{1,2\},\{2,3\},\ldots,\{k-1,k\}$. At each join the runs of the shared letter merge, again supplying the new palindromes we need. The choices for the $k-1$ words are independent, so the logarithm of the count has order
\[
 (k-1)\left(\frac{n}{k-1}\right)^{2/3}=(k-1)^{1/3}n^{2/3}.
\]
The letters first occur in the order $1,\ldots,k$, so permuting them gives a further factor of $k!$.

\subsection{Upper bound}

Suppose we know a nonempty prefix of a rich word. Can we predict the next letter? We use the longest palindromic suffix of the prefix to specify a reference symbol. The idea is to continue the repetition when the suffix is highly periodic and to extend the palindrome otherwise. We call any other letter whose addition preserves richness an \emph{alternative}. 

Write $B_k(n)=(k-1)^{1/3}n^{2/3}$. Suppose we could show that alternatives are chosen only $O(B_k(n))$ times. The first letter, the positions of these choices, and the letters chosen there determine the word. Allowing $n$ positions and $k$ letters for each choice would give an upper bound of order $B_k(n)\log n$ on $\log\Rn_k(n)$.

How can we specify the positions and letters more efficiently? Suppose that, as we reconstruct the word from left to right, we keep a running list of all the alternatives available to us. Whenever we choose an alternative, we record its index in the list. Since we can generate the list as we reconstruct the word, each recorded index specifies both the position at which an alternative is chosen and the letter chosen there.

There is still a difficulty. The list can be long, and specifying which entries are chosen can be just as expensive as specifying the positions of the choices themselves. The key idea is to partition the list in such a way that, in each resulting list, either there are few entries or very few of them can be chosen.

How do we find such a partition? Recall that each position of a rich word introduces a new palindrome. We number the letters in order of first occurrence and record separately the positions introducing palindromes of length one or two. At each remaining position, we consider only those alternatives $b$ that would introduce a palindrome $brb$ with $r$ nonempty. We group these alternatives according to the least period\footnote{We number positions starting at $1$. A positive integer $p\leq |w|$ is a period of $w$ if $w[i]=w[i+p]$ for all $1\leq i\leq |w|-p$.} of $r$, keeping one list for each interval $[j,2j)$ with $j$ a power of two. See Table~\ref{tab:period-list-example}.

For small periods, the lists can be long, but we show that richness severely restricts the number of entries that can be chosen. For large periods, the lists themselves are short. In this case, we can afford to count every subset of the list as a possible set of chosen entries.

The main contribution to the logarithm of our upper bound comes from the lists for which these two restrictions balance. In Section~\ref{sec:encoding}, we show that the contributions decrease sufficiently quickly on either side of this range that their sum is $O(B_k(n))$. Accounting for the positions introducing palindromes of length one or two and restoring the letter names gives
\[\log\Rn_k(n)\leq \log(k!)+O(B_k(n)).\]

\section{The lower bound}\label{sec:lower}

We first construct a family of binary rich words. The construction starts with two words, $\word{0011}$ and $\word{0101}$. Call a binary rich word \emph{admissible} if it uses both letters, begins with a longest run of zeroes, and ends with a longest run of ones. The two words above are admissible, and each has two copies of each letter. Let $A(m)$ denote the number of admissible words of length $m$.

\subsection{Joining two words}

Consider the two substitutions
\[  L(0)=0,\qquad L(1)=01,\qquad H(0)=01,\qquad H(1)=1.\]
For words $x$ and $y$, define $J(x,y)=L(x)H(y)$.  Write $|x|_a$ for the number of $a$'s in $x$. For a binary word $x=x_1\cdots x_m$, we have
\[ L(x)0=0\,1^{x_1}0\,1^{x_2}0\cdots 1^{x_m}0.\]
This is the binary case of the map $G$ used by Glass~\cite{Glass:2026}. The substitutions $L$ and $H$ are elementary episturmian morphisms (see Glen et al.~\cite[Section~6]{Glen&Justin&etal:2009}). We include a short proof of the property we need at the join.
\begin{lemma}\label{lem:substitutions}
If $x$ is a binary rich word, then $L(x)0$ and $1H(x)$ are rich.
\end{lemma}
\begin{proof}
Let $v$ be a (possibly empty) palindromic factor of $x$. Every image under $L$ begins with $0$, so an occurrence of $v$ in $x$ gives an occurrence of $L(v)0$ in $L(x)0$, using the appended zero if the occurrence is a suffix. The numbers of ones between consecutive zeroes in $L(v)0$ are exactly the letters of $v$, in order. Since $v$ is a palindrome, these gap sizes read the same in both directions, so $L(v)0$ is a palindrome. The gap sizes also determine $v$. Since $x$ is rich, each position of $x$ introduces one new palindrome ending with the letter at that position. Thus $|x|_0$ nonempty palindromic factors of $x$ end in $0$ and $|x|_1$ end in $1$. Including $v=\varepsilon$, it follows that $L(x)0$ has $|x|_0+|x|_1+1=|x|+1$ distinct palindromes beginning and ending with $0$.

For each of the $|x|_1$ palindromic factors $v$ ending in $1$, removing the first and last zeroes from $L(v)0$ gives a palindrome beginning and ending in $1$. Together with the palindromes beginning and ending in $0$, this gives $|x|+1+|x|_1=|L(x)0|$ distinct nonempty palindromes. Thus $L(x)0$ is rich. Let $y$ be obtained from $x$ by reversing it and interchanging $0$ and $1$. These operations preserve richness, and applying them to $L(y)0$ gives $1H(x)$.
\end{proof}

\begin{lemma}\label{lem:join}
If $x$ and $y$ are admissible, then $J(x,y)$ is admissible.
\end{lemma}

\begin{proof}
Let $j_1$ be the length of the last run of ones in $x$, and let $j_2$ be the length of the first run of zeroes in $y$. By Lemma~\ref{lem:substitutions}, $u_0=L(x)0$ and $u_1=1H(y)$ are rich. Both occur in $J(x,y)$. The word $u_0$ has no $11$, and $u_1$ has no $00$, so any palindrome common to the two words is alternating. All alternating palindromes in $u_0$ occur in its suffix $(01)^{j_1}0$. Indeed, the ones in any alternating factor of $u_0$ come from a single run of ones in $x$, and no such run has length greater than $j_1$. There are $2j_1+1$ nonempty alternating palindromes in this suffix. There are two of each odd length below $2j_1+1$ and one of length $2j_1+1$. Similarly, $u_1$ has $2j_2+1$ nonempty alternating palindromes.

At the join, $L(x)$ ends with $(01)^{j_1}$ and $H(y)$ begins with $(01)^{j_2}$. The resulting block $(01)^{j_1+j_2}$ contains both alternating palindromes of each odd length from $1$ to $2(j_1+j_2)-1$. Counting these together with the nonalternating palindromes in $u_0$ and $u_1$ gives at least
\[  (|u_0|-2j_1-1)+(|u_1|-2j_2-1)+2(j_1+j_2)=|J(x,y)|\]
distinct nonempty palindromes. This proves that $J(x,y)$ is rich.

It remains to check that $J(x,y)$ is admissible. Each run of zeroes in $x$ gains one zero in $L(x)$ from the image of the one that follows it. All other zeroes in $L(x)$ are isolated. Since $x$ begins with a longest run of zeroes, so does $L(x)$. The zeroes in $H(y)$ are isolated and the boundary between $L(x)$ and $H(y)$ is $10$, so the initial run is also a longest run of zeroes in $J(x,y)$. The same argument, with the letters interchanged and the order reversed, shows that $J(x,y)$ ends with a longest run of ones.
\end{proof}

\subsection{How many choices can we make?}

Let $\BT$ be a binary tree rooted at $(1,1)$ in which a vertex $(i_0,i_1)$
has left and right children
\begin{equation}\label{eq:tree}
                         (i_0,i_0+i_1),\qquad (i_0+i_1,i_1).
\end{equation}
Reading each pair $(i_0,i_1)$ as the fraction $i_0/i_1$ gives the Calkin--Wilf tree~\cite{Calkin&Wilf:2000}.
For an integer $m_*\geq 2$, we truncate $\BT$ by making a vertex a leaf exactly when $i_0+i_1> m_*$. We call this truncated binary tree $\BT_{m_*}$.

\begin{lemma}\label{lem:coprime-tree}
Every ordered pair of coprime positive integers occurs exactly once in $\BT$. The tree $\BT_{m_*}$ has $\Theta(m_*^2)$ leaves.
\end{lemma}
\begin{proof}
The two children of $(i_0,i_1)$ have coprime components whenever $i_0$ and $i_1$ are coprime. Conversely, subtracting the smaller component from the larger recovers the parent. Starting from a coprime pair, this procedure ends at $(1,1)$. Reversing these steps gives a path from $(1,1)$ to the given pair, and this path is unique because each step toward the root is forced. Since the sum of the components decreases at each step, every such pair with $i_0+i_1\leq m_*$ also occurs in the finite tree.

We now count the leaves. Consider a leaf node $(i_0,i_1)$ and without loss of generality suppose its parent is $(i_0-i_1,i_1)$. By definition, we have $(i_0-i_1)+i_1\leq m_*$. But this implies $i_0\leq m_*$. The same argument shows that $i_1\leq m_*$. Thus there are at most $m_*^2$ leaves.

For the lower bound, let $d=\lfloor m_*/2\rfloor$. Each coprime pair in $\{1,\ldots,d\}^2$ labels an internal vertex, since its components sum to at most $m_*$. The number of pairs with a common divisor greater than one is at most
\[
   \sum_{j=2}^{d}\lfloor d/j\rfloor^2
   \leq d^2\left(\frac14+\int_2^\infty x^{-2}\,dx\right)
   =\frac{3d^2}{4}.
\]
Hence there are at least $d^2/4$ internal vertices. Every internal vertex has two children, so the tree has one more leaf than internal vertices. This gives the required $\Omega(m_*^2)$ leaves.
\end{proof}

\begin{lemma}\label{lem:binary}
There is a constant $\gamma_2>0$ such that $\log A(m)\geq \gamma_2m^{2/3}$ for all $m\geq 4$.
\end{lemma}

\begin{proof}
We use $\BT_{m_*}$ to specify the order in which we join words. At each leaf we choose either $0011$ or $0101$, and at each internal vertex we join the two child words using $J$. By Lemma~\ref{lem:join}, the word at the root is admissible. We want a tree with many leaves whose root word still has length at most $m$. To decide where to branch, we keep track of how much each zero and each one at a vertex contributes to the length of the root word.

Let $w$ be the word at the root. At a vertex carrying the word $v$, let $i_0$ be the number of letters of $w$ contributed by each zero of $v$, and let $i_1$ be the corresponding number for each one. Thus $v$ contributes $i_0|v|_0+i_1|v|_1$ letters to $w$. At the root, each letter contributes itself, so the pair is $(1,1)$. The left and right substitutions give precisely the child labels in~\eqref{eq:tree}. Use the truncated tree of Lemma~\ref{lem:coprime-tree}. Each leaf then contributes $2i_0+2i_1\leq 4m_*$ letters to $w$, since each leaf word has two zeroes and two ones. With at most $m_*^2$ leaves, the root word has length at most $4m_*^3$. Figure~\ref{fig:cost-tree} shows the construction for $m_*=4$.

\begin{figure}[htbp]
\centering
\begingroup
\small
\setlength{\unitlength}{1pt}%
\setlength{\fboxsep}{2pt}%
\begin{picture}(300,90)
  % Successive branch directions are (3,1), (3,2), and (1,1).
  \thinlines
  \put(135,76){\line(-3,-1){42}}  \put(165,76){\line(3,-1){42}}
  \put(69,51){\line(-3,-2){18}}   \put(87,51){\line(3,-2){15}}
  \put(213,51){\line(-3,-2){15}}  \put(231,51){\line(3,-2){18}}
  \put(36,27){\line(-1,-1){10}}   \put(48,27){\line(1,-1){10}}
  \put(252,27){\line(-1,-1){10}}  \put(264,27){\line(1,-1){10}}
  \put(150,81){\makebox(0,0){$(1,1)$}}
  \put(78,57){\makebox(0,0){$(1,2)$}}
  \put(222,57){\makebox(0,0){$(2,1)$}}
  \put(42,33){\makebox(0,0){$(1,3)$}}
  \put(114,33){\makebox(0,0){\fbox{$(3,2)$}}}
  \put(186,33){\makebox(0,0){\fbox{$(2,3)$}}}
  \put(258,33){\makebox(0,0){$(3,1)$}}
  \put(18,9){\makebox(0,0){\fbox{$(1,4)$}}}
  \put(66,9){\makebox(0,0){\fbox{$(4,3)$}}}
  \put(234,9){\makebox(0,0){\fbox{$(3,4)$}}}
  \put(282,9){\makebox(0,0){\fbox{$(4,1)$}}}
\end{picture}
\endgroup
\caption{The tree for $m_*=4$. A vertex has children when its components sum to at most $4$.
Each boxed leaf holds either $\word{0011}$ or $\word{0101}$. Either choice
at a leaf $(i_0,i_1)$ contributes $2i_0+2i_1$ letters to the root word.
The six independent choices give $2^6$ words, each of length $68$.}
\label{fig:cost-tree}
\end{figure}
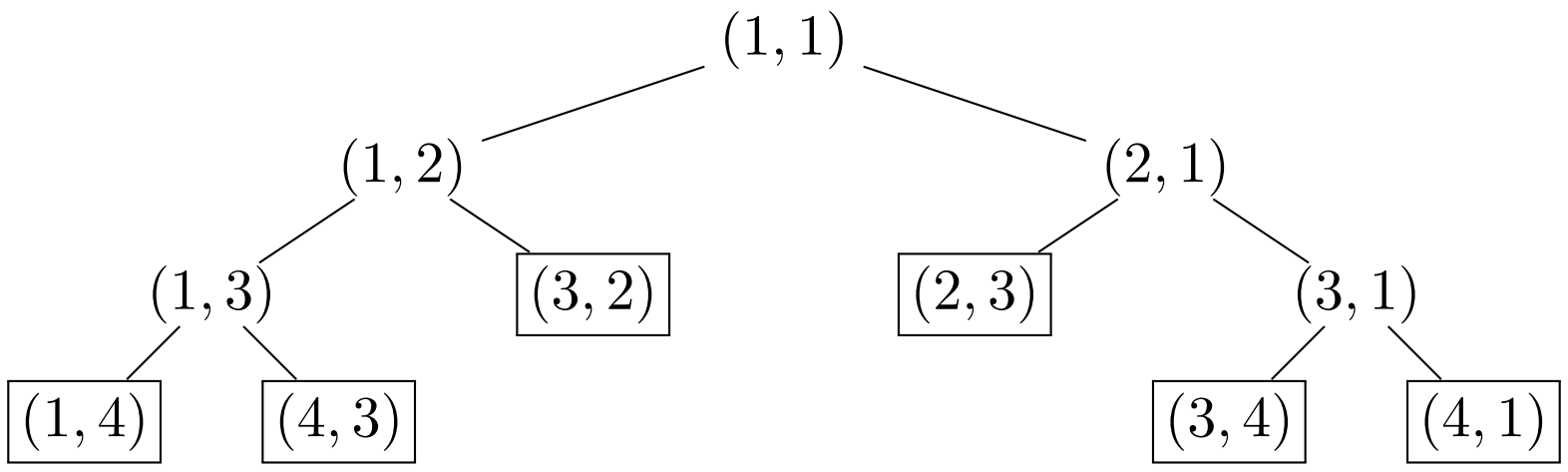

Different choices at the leaves give different words. Both choices at a leaf have two zeroes and two ones. At each internal vertex, the substitutions give
\[
 |J(x,y)|_0=|x|+|y|_0,\qquad |J(x,y)|_1=|x|_1+|y|.
\]
Starting at the leaves, these identities determine the letter counts at every vertex from the tree alone. In particular, given $J(x,y)$, we know where $L(x)$ ends and $H(y)$ begins, since $|L(x)|=|x|+|x|_1$. In $L(x)$, each zero begins a block $0$ or $01$. In $H(y)$, each one ends a block $1$ or $01$. This determines both $x$ and $y$. Repeating this at each vertex recovers the word at every leaf.

For $m$ large enough, take $m_*=\lfloor(m/4)^{1/3}\rfloor$. We have obtained $2^{\Theta(m_*^2)}$ words, all of the same length and all of length at most $m$. Append ones to reach length $m$. Each appended one extends a longest run of ones and hence introduces a new power of $1$. The resulting words are still admissible and distinct. Since $m_*$ has order $m^{1/3}$, this proves the bound for all sufficiently large $m$. For each remaining $m\ge4$, we can append ones to $\word{0011}$ and $\word{0101}$ to get two admissible words. Decreasing $\gamma_2$ if necessary gives the result.
\end{proof}

\subsection{Extending to a larger alphabet}

Suppose first that $n\ge4(k-1)$. Write $n=m_1+\cdots+m_{k-1}$, where the $m_i$ differ by at most one. Each $m_i$ is at least $4$. For $1\leq i<k$, take an admissible word of length $m_i$ and replace $0$ by $i$ and $1$ by $i+1$. Call the result $w_i$. We show that $w_1w_2\cdots w_{k-1}$ is rich.

Suppose $w_1\cdots w_i$ is rich, where $i<k-1$, and let $b=i+1$. The prefix $w_1\cdots w_i$ and the next block $w_{i+1}$ share just the letter $b$. The prefix ends in a longest run $b^{j_1}$, since $b$ occurs only in $w_i$. The next block starts with a longest run $b^{j_2}$. When we count the palindromes in the two words separately, the ones counted twice are exactly $b,b^2,\ldots,b^{\min(j_1,j_2)}$. On joining the two runs we gain the new palindromes $b^{\max(j_1,j_2)+1},\ldots,b^{j_1+j_2}$. There are $\min(j_1,j_2)$ of these, which makes up for every palindrome counted twice. Since $w_1$ is rich, induction now proves the claim.

Let $w=w_1\cdots w_{k-1}$, and let $\pi$ be a permutation of the alphabet $\{1,\ldots,k\}$. Write $\pi(w)$ for the word obtained by replacing each letter $i$ of $w$ by $\pi(i)$. Since the letters first occur in $w$ in the order $1,2,\ldots,k$, the $i$th distinct letter encountered when reading $\pi(w)$ from left to right is $\pi(i)$. Thus $\pi(w)$ determines $\pi$. Applying $\pi^{-1}$ recovers $w$, and the prescribed block lengths then determine $w_1,\ldots,w_{k-1}$. All $k!$ permutations give disjoint sets of rich words, so
\begin{equation}\label{eq:product}
                     \full(n)\ge k!\prod_{i=1}^{k-1} A(m_i).
\end{equation}
Each $m_i$ is at least $n/(2(k-1))$. Taking logarithms and applying Lemma~\ref{lem:binary} gives
\[ \log\full(n)\geq\log(k!)+\gamma_2\,2^{-2/3}(k-1)^{1/3}n^{2/3}. \]

It remains to consider $k\leq n<4(k-1)$. Write the $k$ letters in any order and repeat the last letter to reach length $n$. Each first occurrence introduces a length-$1$ palindrome, and each repetition introduces a new power of the last letter. This gives $\full(n)\geq k!$. Since $n<4(k-1)$ and $k!\geq 2^{k-1}$, we have
\[  (k-1)^{1/3}n^{2/3} \leq 4^{2/3}(k-1)\leq \frac{4^{2/3}}{\log 2}\log(k!).\]
It follows that
\[ \log \full(n)\geq \log(k!) \geq \frac{\log 2}{\log 2+4^{2/3}}\bigl(\log(k!)+(k-1)^{1/3}n^{2/3}\bigr).\]
Taking $\gamma_0=\min(2^{-2/3}\gamma_2,\,\log 2/(\log 2+4^{2/3}))$ gives both lower bounds in Theorem~\ref{thm:main}.

\section{Palindromes with distinct boundary letters}\label{sec:switch}

Let $w$ be a word over an alphabet of size $q$. Recall that a positive integer $p\leq |w|$ is a period of $w$ if $w[i]=w[i+p]$ whenever both positions lie in $w$. Write $\per(w)$ for the least period of a nonempty word $w$. A \emph{border} of $w$ is a word that is both a prefix and a suffix of $w$. The longest proper border, which may be empty, has length $|w|-\per(w)$. We use the following consequence of the Fine--Wilf theorem~\cite{Fine&Wilf:1965}. If $v$ is a nonempty factor of $w$ and $|v|\geq \per(v)+\per(w)$, then $\per(w)=\per(v)$. Indeed, Fine--Wilf gives $\gcd(\per(v),\per(w))$ as a period of $v$, so $\per(v)$ divides $\per(w)$. A block of $\per(w)$ consecutive letters in $v$ is therefore a power of a word of length $\per(v)$. Repeating this block in both directions recovers $w$ on its original interval, so $w$ also has period $\per(v)$.

Suppose $w$ is rich, and let $\Pal(w)$ denote its set of palindromic factors, including $\eps$. For each $r\in\Pal(w)$, let $\E(w,r)$ be the set of unordered pairs $\{a,b\}$ of distinct letters for which $arb$ or $bra$ occurs in $w$. When $r$ is nonempty, we call such a factor a \emph{palindromic switch}, or an \emph{$r$-switch}, following Rukavicka~\cite[Definition~2.4]{Rukavicka:2021}. We count a switch and its reversal only once and denote the switch by $(r,\{a,b\})$. Thus there are $|\E(w,r)|$ distinct $r$-switches. For integers $1\leq p\leq m$, let
\[
 \Sw_w(p,m)=  \bigl\{(r,\{a,b\})\mid r\in\Pal(w),\ \{a,b\}\in\E(w,r),\ 1\leq |r|\leq m,\ \per(r)\leq p\bigr\}.
\]
We will show that $|\Sw_w(p,m)|=O(qpm)$ by induction on the \emph{palindrome tree} $\PT_w$. Its vertices are the palindromic factors of $w$, and its root is $\eps$. The parent of a nonempty palindrome $u$ is its longest proper palindromic suffix, which is also its longest proper border.

We need to know how many switches the children of a vertex can contribute and how much longer they are than their parent. The next two lemmas address the first question. To compare a switch with interior $u$ to the pairs at its parent $r$, we consider its first occurrence in either orientation. A shorter factor with interior $r$ makes its first appearance up to reversal at the same endpoint. Its boundary letters may coincide, which is why the next lemma allows $c=b$.

\begin{lemma}\label{lem:first-switch}
Let $u\neq \eps$ be a palindromic factor of a rich word $w$. Let $r$ be the longest proper palindromic suffix of $u$ and $c$ be the letter following the prefix $r$ in $u$. Suppose $a\neq b$ and the first occurrence of either $aub$ or $bua$ in $w$ is an occurrence of $aub$ ending at position $i$. Then the first occurrence of either $crb$ or $brc$ in $w$ is the occurrence of $crb$ ending at position $i$.
\end{lemma}

\begin{proof}
Since $u$ begins with $rc$ and is a palindrome, it ends with $cr$. Thus $crb$ ends at position $i$. Since $w$ is rich, a new palindromic suffix $s$ ends at $i$. If $|s|>|u|+2$, then $s$ begins with $bua$, which gives an earlier occurrence of $bua$. If $|s|=|u|+2$, then $s=aub$, which contradicts $a\ne b$. Finally, if $|r|+2<|s|<|u|+2$, deleting the first and last letters of $s$ gives a proper palindromic suffix of $u$ longer than $r$. Hence $|s|\leq |r|+2$. It follows that $s$ is a suffix of $crb$ and, by reversal, a prefix of $brc$. An earlier occurrence of either word would therefore give an earlier occurrence of $s$.
\end{proof}

\begin{lemma}\label{lem:boundary-branching}
Let $w$ be a finite rich word over a $q$-letter alphabet. Then $|\E(w,\eps)|\leq q-1$. Moreover, for each vertex $r$ of $\PT_w$,
\[ |\E(w,u)|\leq |\E(w,r)| \quad\text{for each child $u$ of $r$},
 \qquad
 \sum_{u\text{ child of }r} |\E(w,u)|\leq 2|\E(w,r)|.\]
\end{lemma}

\begin{proof}
Fix a vertex $r$ of $\PT_w$ and a letter $c$. Let $M_c$ be the number of switches $(u,T)$ for which $u$ is a child of $r$ beginning with $rc$. More formally, we define
\[
M_c=\bigl|\{(u,T)\mid u\text{ is a child of }r,\;
                  rc\text{ is a prefix of }u,\;
                  T\in\E(w,u)\}\bigr|.
\]
We show that at least $M_c$ pairs in $\E(w,r)$ contain $c$, i.e., $M_c \leq |\{T\in\E(w,r)\mid c\in T\}| \leq |\E(w,r)|$. Suppose $M_c>0$.

For each of the $M_c$ switches $(u,T)$, take the first occurrence in $w$ of either $aub$ or $bua$, where $T=\{a,b\}$. Name the letters so that the chosen occurrence is $aub$. We claim that the $M_c$ chosen occurrences have distinct final letters. Indeed, suppose two chosen occurrences $aub$ and $a'u'b$ have the same final letter $b$. Since both $u$ and $u'$ begin with $rc$, Lemma~\ref{lem:first-switch} implies that both occurrences end at the first occurrence of $crb$. Thus $u$ and $u'$ end at the same position. If their lengths differ, assume $|u'|<|u|$. Then $u'$ is a proper palindromic suffix of $u$ longer than $r$, contradicting the choice of $r$ as the parent of $u$. Hence $u$ and $u'$ have the same length and endpoint, so $u=u'$ and $a=a'$. This proves the claim.

Let $a''u''b''$ be the chosen occurrence that ends earliest. Its prefix $a''rc$ ends strictly before the end of every chosen occurrence. If one of them ended in $a''$, Lemma~\ref{lem:first-switch} would rule out this earlier occurrence of $a''rc$. Thus $a''$ and the $M_c$ final letters are distinct. The prefix $a''rc$ of the earliest occurrence and the suffixes $crb$ of all the chosen occurrences show that each of these letters occurs opposite $c$ across $r$. At most one of these $M_c+1$ letters equals $c$, so there are at least $M_c$ pairs in $\E(w,r)$ containing $c$.

Let $u$ be a child of $r$, and let $c$ be the letter immediately following the prefix $r$ in $u$. Then $M_c$ counts all $|\E(w,u)|$ distinct $u$-switches. By the preceding paragraph, $|\E(w,u)|\leq M_c \leq |\E(w,r)|$. To bound the sum over all children, observe that each child begins with $rc$ for exactly one letter $c$. Thus summing $M_c$ over all letters $c$ counts the contribution of each child exactly once, giving
\[\sum_{u\text{ child of }r}|\E(w,u)|=\sum_c M_c\leq \sum_c \bigl|\{T\in\E(w,r)\mid c\in T\}\bigr|=2|\E(w,r)|.\]
The last equality holds because each pair $\{a,b\}\in\E(w,r)$ is counted once for $c=a$ and once for $c=b$.

Finally, we show that $|\E(w,\eps)|\leq q-1$.  Read $w$ from left to right. Suppose we encounter $ab$ with $a\neq b$ and $b$ has appeared before. By richness, a new palindromic suffix must end here. Since $b$ itself has appeared previously, it is not the new palindromic suffix. So the new palindromic suffix ends in $ab$ and begins with $ba$, giving an earlier occurrence of $ba$. Thus if the current occurrence of $ab$ is the first occurrence of $ab$ or $ba$, then $b$ appears here for the first time. There are at most $q-1$ first occurrences of letters after the first letter of $w$, and each introduces at most one unordered pair to $\E(w,\eps)$, hence $|\E(w,\eps)|\leq q-1$.
\end{proof}

\begin{lemma}\label{lem:child-periods}
Let $r$ be a nonempty vertex of $\PT_w$. Every child $u$ of $r$ satisfies $\per(u)=|u|-|r|\geq\per(r)$, and at most one child satisfies $\per(u)\leq |r|-\per(r)$.
\end{lemma}
\begin{proof}
The longest proper border of $u$ is $r$, so $\per(u)=|u|-|r|$. Since $r$ is a prefix of $u$, we have $\per(r)\leq\per(u)$. If $|r|\geq\per(r)+\per(u)$, the consequence of the Fine--Wilf theorem above gives $\per(u)=\per(r)$. Thus $u$ is uniquely determined by extending $r$ by one full period.
\end{proof}

\begin{lemma}\label{lem:flanks}
Let $w$ be a finite rich word over a $q$-letter alphabet. For integers $1\leq p\leq m$,
\[ |\Sw_w(p,m)|\leq 4(q-1)pm.\]
\end{lemma}
\begin{proof}
In $\PT_w$ keep only the root and the nonempty palindromes $r$ with $|r|\leq m$ and $\per(r)\leq p$. These form a subtree since least periods are nondecreasing along paths from the root by Lemma~\ref{lem:child-periods}. Throughout this proof, children and descendants refer to this subtree. For each nonempty vertex $r$, write $e_r=|\E(w,r)|$, $p_r=\per(r)$, and $\ell_r=|r|-p_r$, the length of its parent. Let $S_r$ count the switches contributed by $r$ and its descendants in this subtree.

We seek a bound of the form $S_r\leq(m-\ell_r)W_r$, where $W_r$ is a nonnegative weight assigned to each nonempty vertex $r$ of the subtree. Of the $m-\ell_r$ lengths available, the step from the parent of $r$ to $r$ accounts for $p_r$, leaving $m-|r|$ for its descendants. Suppose we can choose nonnegative weights $W_r$ satisfying $e_r\leq p_rW_r$ and $\sum_u W_u\leq W_r$, where $u$ ranges over the children of $r$.

We prove $S_r\leq(m-\ell_r)W_r$ by induction on the height of the subtree rooted at $r$. If $r$ is a leaf, then $S_r=e_r\leq p_rW_r\leq(m-\ell_r)W_r$ since $p_r+\ell_r=|r|\leq m$.

Otherwise, the subtree rooted at each child $u$ of $r$ has smaller height. Applying the induction hypothesis to each $u$ and using $\ell_u=|r|$ gives $S_u\leq(m-\ell_u)W_u=(m-|r|)W_u$. Thus
\[ S_r=e_r+\sum_u S_u\leq p_rW_r+(m-|r|)\sum_u W_u\leq(m-\ell_r)W_r.\]

The condition $e_r\leq p_rW_r$ suggests taking $W_r=e_r/p_r$.
However, with this choice, the sum of the weights of the
children of $r$ can exceed the weight of $r$. To see how we
might modify this choice, let $a=p_r$ and $b=\ell_r+1$.

 By Lemmas~\ref{lem:boundary-branching} and~\ref{lem:child-periods}, the children of $r$ contribute at most $2e_r$ switches, all with $p_u\geq a$. At most one child has $p_u<b$, and any such child contributes at most $e_r$ switches. We split the sum $\sum_u e_u/p_u$ into two, one containing all switches with $p_u<b$ and filled with other switches until it has $e_r$ members or none remain, and the other containing the remaining at most $e_r$ switches. The periods in the two groups are at least $a$ and $b$, respectively. Thus $\sum_u e_u/p_u\leq e_r(1/a+1/b)$. Since $\ell_u+1=|r|+1=a+b$ for every child $u$ of $r$, dividing the preceding inequality by $a+b$ gives
\[ \sum_u\frac{e_u}{p_u(\ell_u+1)}\leq \frac{e_r}{a+b}\left(\frac1a+\frac1b\right)=\frac{e_r}{ab}.\]
If we take $W_r=e_r/(p_r(\ell_r+1))$, the sum of the weights of the children of $r$ is at most the weight of $r$, as desired. However, we still need to ensure that $W_r\geq e_r/p_r$. Whenever $r$ has at least two children, we have $\ell_r+1\leq p$ by Lemma~\ref{lem:child-periods}, and hence $p_r+(\ell_r+1)\leq 2p$. Multiplying by $2p$ therefore gives the required lower bound at $r$ and at each of its children. To cover vertices with longer parents as well, take
\[ W_r=\frac{e_r}{p_r}\max\left(1,\frac{2p}{\ell_r+1}\right).\]
Clearly $W_r\geq e_r/p_r$. If $r$ has at least two children, the weights of $r$ and its children are precisely the preceding weights multiplied by $2p$, so $\sum_u W_u\leq W_r$. If $r$ has only one child $u$, then the result is immediate since $e_u\leq e_r$, $p_u\geq p_r$, and $\ell_u>\ell_r$.

For $|r|=1$, we have $p_r=1$ and $\ell_r=0$, so $W_r=e_r\max(1,2p)=2pe_r$. Hence by Lemma~\ref{lem:boundary-branching},
\[ |\Sw_w(p,m)|=\sum_{|r|=1}S_r\leq 2pm\sum_{|r|=1}e_r\leq 4(q-1)pm.\]
\end{proof}

\section{Factor and palindromic complexity} \label{sec:interlude}

Recall that $F_w(n)$ and $P_w(n)$ denote the number of distinct factors and distinct palindromic factors of length $n$ in $w$, respectively. Bucci et al.~\cite{Bucci&DeLuca&etal:2009} showed that if $w$ is an infinite rich word whose set of factors is closed under reversal, then
\[
    P_w(n)+P_w(n+1)=F_w(n+1)-F_w(n)+2
    \qquad (n\geq 0).
\]
For such words, summing this identity shows that a quadratic upper bound on palindromic complexity yields a cubic upper bound on factor complexity. The set of factors of a rich word need not be closed under reversal. For example, the infinite rich word $01^\omega$ contains $01$ but has no occurrence of $10$. We give a direct argument that applies to every finite or infinite rich word.

\begin{corollary}\label{cor:complexity}
Let $w$ be a finite or infinite rich word over a $k$-letter alphabet. For every $n\geq 1$,
\[P_w(n)=O(kn^2)\qquad\text{and}\qquad F_w(n)=O(kn^3).\]
The implicit constants are absolute.
\end{corollary}

\begin{proof}
Suppose first that $w$ is finite. We begin by bounding the number of ways to extend a palindrome by the same letter on both sides.

Let $r$ be a nonempty palindromic factor of $w$. We claim that at most $|\E(w,r)|+1$ distinct letters $a$ give a factor $ara$ of $w$. List the occurrences of $r$ from left to right, omitting the suffix occurrence, if any. Write $a_1,\ldots,a_t$ for the letters immediately following the listed occurrences, in order.

For $1\leq i<t$, the factor from the beginning of the $i$th occurrence of $r$ to the end of the $(i+1)$st is a palindrome~\cite{Glen&Justin&etal:2009}. Reflection in its center takes the letter immediately after the first of these occurrences to the letter immediately before the second, even if the occurrences overlap. Thus $a_i r a_{i+1}$ occurs in $w$.

Whenever $a_{i+1}$ is absent from $a_1,\ldots,a_i$, the pair $\{a_i,a_{i+1}\}$ belongs to $\E(w,r)$ and has not occurred earlier in the list of consecutive pairs. Thus, apart from the first letter, each distinct letter in the list accounts for a different pair in $\E(w,r)$. At most $|\E(w,r)|+1$ distinct letters follow $r$, which proves the claim.

Every palindrome of length $n\geq3$ has the form $ara$, where $r$ is a palindrome of length $n-2$. Summing over these interiors gives a recurrence similar to that of Rukavicka~\cite[Proposition~2.12]{Rukavicka:2021}, who counts switches in both orientations. We obtain
\[\begin{aligned}
 P_w(n) &\leq \sum_{\substack{r\in\Pal(w)\\ |r|=n-2}}
              \bigl(|\E(w,r)|+1\bigr)\\
        &=P_w(n-2)+\sum_{\substack{r\in\Pal(w)\\ |r|=n-2}}|\E(w,r)|.
\end{aligned}\]
Apply this inequality repeatedly until we reach $P_w(1),P_w(2)\leq k$. The interior lengths decrease by two at each step, so each $r$ contributes at most once. Allowing all nonempty interiors of length at most $n$ gives
\[\begin{aligned}
       P_w(n) &\leq k+\sum_{\substack{r\in\Pal(w)\\1\leq |r|\leq n}}|\E(w,r)|\\
              &=k+|\Sw_w(n,n)|\\
              &\leq k+4(k-1)n^2,
\end{aligned}
\]
where the equality holds because $\per(r)\leq |r|\leq n$ and the last inequality follows from Lemma~\ref{lem:flanks}. Thus $P_w(n)=O(kn^2)$.

We next bound $F_w(n)$ by counting factors up to reversal. Group the distinct length-$n$ factors of $w$ into classes, placing a word and its reversal in the same class whenever both occur. Each class contains at most two words. For each class, let $j$ be the earliest position at which a word in the class ends, and let $x$ be the length-$n$ factor ending there.

Since $w$ is rich, a new palindrome $u$ is introduced at position $j$. We claim that $|u|\leq n$. Otherwise, since $x$ is a suffix of $u$ and $u$ is a palindrome, the reversal of $x$ is a prefix of $u$. This gives an earlier occurrence of a word belonging to the same equivalence class as $x$, a contradiction.

Distinct equivalence classes give distinct ending positions and hence distinct newly introduced palindromes. Since each of these palindromes has length at most $n$, there are at most $\sum\limits_{i=1}^{n}P_w(i)$ equivalence classes. Therefore,
\[ F_w(n)\leq 2\sum_{i=1}^{n}P_w(i)=O\left(k\sum_{i=1}^{n}i^2\right)=O(kn^3).\]

Finally, suppose $w$ is infinite. For each fixed $n$, there are only finitely many distinct length-$n$ factors of $w$. Thus there is a finite prefix $v$ of $w$ containing all of them. Since $v$ is rich and
\[P_w(n)=P_v(n) \qquad\text{and}\qquad F_w(n)=F_v(n), \]
both bounds follow from the finite case.
\end{proof}

\section{Counting rich words one letter at a time}\label{sec:encoding}

Let $w$ be a rich word of length $n$ over an alphabet $\Sigma$ of size $k$, where $2\leq k\leq n$, and recall that $B_k(n)=(k-1)^{1/3}n^{2/3}$. For each nonempty proper prefix $v$ of $w$, we specify a reference symbol $\cho(v)\in\Sigma\cup\{\#\}$, where $\#$ is a marker outside $\Sigma$. We call a letter $b\in\Sigma$ an \emph{alternative} at $v$ if $vb$ is rich and $b\ne\cho(v)$. We do not require that appending the reference symbol preserve richness.

The first letter of $w$, the positions at which alternatives are chosen, and the letters chosen at those positions determine $w$. We first establish restrictions on when alternatives can be chosen. We then count the ways of specifying the positions and the letters together.

\subsection{How often can an alternative be chosen?}

Fix a nonempty proper prefix $v$ of $w$. Let $u$ be its longest palindromic suffix, and let $m=|u|$, $p=\per(u)$, and $\ell=m-p$. Every shorter palindromic suffix of $v$ is a proper suffix of $u$. Since $u$ is a palindrome, its longest proper palindromic suffix is its longest proper border, of length $\ell$. Thus $m$ and $\ell$ are the lengths of the two longest palindromic suffixes of $v$, counting the empty word as a palindrome.

Let $a$ be the letter immediately preceding $u$ in $\#v$, so $a=\#$ when $u=v$. If $a\in\Sigma$, appending $a$ to $v$ gives the palindromic suffix $aua$. Alternatively, we can continue the period of $u$ by appending $c=u[m-p+1]$. Since $u$ is a palindrome, $c=u[p]$. Which of these two symbols should we use as a reference? We take $a$ when $p$ is large relative to $m$ and $c$ when it is small. More precisely, we define
\[
 \cho(v)=
 \begin{cases}
 a,&\text{if }3p\geq m,\\
 c,&\text{if }3p<m.
 \end{cases}
\]
If $\cho(v)=\#$, every letter $b\in\Sigma$ for which $vb$ is rich is an alternative. We will also use the fact that $\#w$ is rich, since $\#$ itself is the only nonempty palindromic factor containing the marker.

For $b\in\Sigma$, let $m'$ and $\ell'$ be the lengths of the two longest palindromic suffixes of $vb$. We have $m'\leq m+2$ and $\ell'\leq\ell+2$. Indeed, deleting the first and last letters of any palindromic suffix of $vb$ of length at least two gives a palindromic suffix of $v$. Applying this observation to the longest palindromic suffix gives the first inequality when $m'\geq 2$. If $\ell'\geq 2$, applying it to both suffixes gives two palindromic suffixes of $v$ of distinct lengths, the shorter of length $\ell'-2$. Thus $\ell'-2\leq\ell$. For suffixes of length zero or one the corresponding inequalities are immediate.

Why keep track of the second-longest palindromic suffix? Consider $v=10^m$ with $m\geq4$. Here $p=1$ and $\cho(v)=0$. Appending the alternative $1$ gives the palindrome $10^m1$. The longest palindromic suffix grows from length $m$ to $m+2$, as much as possible, but the second-longest shrinks from length $m-1$ to $1$.

In general, the sum of the two lengths can increase by at most four. We measure how far the increase falls short of four by the \emph{shortfall}
\begin{equation}\label{eq:loss}
 D(v,b)=(m+2-m')+(\ell+2-\ell').
\end{equation}
In the preceding example $D(10^m,1)=m$, all of which comes from the second term.

We can now explain the choice of $\cho(v)$. Suppose the new palindrome has length at least three. As the proof below shows, if $b\ne a$, the first term in~\eqref{eq:loss} is at least $p$. If $b\ne c$, the second term is at least $m-2p$. We choose the reference symbol that gives the larger of these two lower bounds for an alternative. The bounds agree when $p=m-2p$, or equivalently $3p=m$.

\begin{lemma}\label{lem:loss}
If $b$ is an alternative and the longest palindromic suffix of $vb$ is $brb$ with $r\ne\eps$, then $D(v,b)\geq m/3$.
\end{lemma}
\begin{proof}
If $b\ne a$, then $r$ is a proper palindromic suffix of $u$. Hence $m+2-m'=m-|r|\geq m-\ell=p$.

Suppose $b\ne c$. Every proper palindromic suffix $s$ of $u$ with $|s|\geq p$ is preceded in $u$ by $c$. Indeed, $s$ is also a prefix of $u$, so its $p$th letter is $u[p]=c$. In the suffix occurrence of $s$, this letter lies exactly $p$ positions after the letter preceding $s$. Since $p$ is a period of $u$, the two letters agree. The only possible palindromic suffix of $vb$ of length at least $p+2$ is therefore $bub$. Deleting the ends of any other such suffix would give a proper palindromic suffix of $u$ of length at least $p$ preceded by $b$. Thus $\ell'<p+2$, giving $\ell+2-\ell'>m-2p$.

Since $b$ is an alternative, $b\ne a$ if $3p\geq m$ and $b\ne c$ otherwise. In either case $D(v,b)\geq\max(p,m-2p)\geq m/3$.
\end{proof}

\subsection{Grouping alternatives by least period}

To encode the positions and values of the alternatives together, we first remove the dependence on the names of the letters. We work with \emph{restricted growth representatives} of rich words. To obtain the restricted growth representative of a word $w$, replace all instances of the first letter by $1$, all instances of the next previously unseen letter by $2$, and so forth. The purpose is to make the instruction ``append a new letter'' unambiguous. For example, extending the word $\word{112}$ by a new letter can only result in $\word{1123}$.

Let $w=w_1\cdots w_n$ be the restricted growth representative of a rich word, with alphabet $\Sigma=\{1,\ldots,k\}$. The first letter is $w_1=1$. For $2\leq i\leq n$, write $v_i=w_1\cdots w_{i-1}$ for the prefix before position $i$. For $h\in\{1,2\}$, define
\[
 I_h(w)=\{\,i\in\{2,\ldots,n\}\mid
       \text{the longest palindromic suffix of }v_iw_i\text{ has length }h\,\}.
\]
Each of these positions introduces a new palindrome. There are at most $k$ length-one palindromes and at most $k$ length-two palindromes in $w$. Thus $|I_1(w)|,|I_2(w)|\leq k$.

%To count the ways in which alternatives can be chosen, we will group them according to the least period of $r$. The motivation for this grouping is that the least period allows us to control both the number of available alternatives and the number of alternatives that can be chosen. When the least period is large, we will show that the number of available alternatives is small by exploiting the fact that palindromes with large least periods cannot have distinct centers close together. When the least period is small, Lemma~\ref{lem:flanks} allows us to obtain a stronger bound on the number of alternatives that can be chosen. By grouping least periods between consecutive powers of two, we obtain both an upper and a lower bound on the least period within each group that differ by at most a factor of two.

For each power of two $j\leq n$, let $\mathcal{Q}_w(j)$ be the list of all pairs $(v_i,b)$ for which $i\notin I_1(w)\cup I_2(w)$, the letter $b$ is an alternative at $v_i$, and the longest palindromic suffix of $v_i b$ is $brb$ for some nonempty $r$ satisfying
\begin{equation}\label{eq:streams}
                 j\leq\per(r)<2j.
\end{equation}
Order $\mathcal{Q}_w(j)$ by increasing $i$, and then by increasing $b$ at the same position. Define two sublists in the order inherited from $\mathcal{Q}_w(j)$.
\begin{description}
\item[Chosen pairs.] $\mathcal{C}_w(j)$ consists of the pairs $(v_i,b)$ in $\mathcal{Q}_w(j)$ with $b=w_i$.
\item[Unchosen pairs.] $\mathcal{U}_w(j)$ consists of the pairs $(v_i,b)$ in $\mathcal{Q}_w(j)$ with $b\ne w_i$.
\end{description}
Then
\[
 |\mathcal{Q}_w(j)|=|\mathcal{C}_w(j)|+|\mathcal{U}_w(j)|.
\]

To determine $w$, it suffices to know $I_1(w)$, $I_2(w)$, and the indices of the chosen entries in each list $\mathcal{Q}_w(j)$. Suppose we have recovered $v_i$. If $i\in I_1(w)$, then $w_i$ is a new letter, so we append the next unused letter. If $i\in I_2(w)$, we append $w_{i-1}$.

If $i\notin I_1(w)\cup I_2(w)$, we generate the entries $(v_i,b)$ of each list in order, continuing the numbering from the preceding positions. This requires only $v_i$ and $b$, since we can test whether $v_i b$ is rich and compute its longest palindromic suffix. If a chosen index occurs among these entries, we append the corresponding letter. If none occurs, we append $\cho(v_i)$. Indeed, the actual extension $v_iw_i$ is rich and its longest palindromic suffix has length at least three. If $w_i\ne\cho(v_i)$, the pair $(v_i,w_i)$ must therefore be a chosen entry in exactly one list. Thus, if no entry is chosen at position $i$, then $\cho(v_i)=w_i$. In particular, we never append $\#$ when reconstructing $w$.

For example, consider the word $w=\word{12322322}$. Here $I_1(w)=\{2,3\}$ and $I_2(w)=\{5\}$. Table~\ref{tab:period-list-example} shows the lists $\mathcal{Q}_w(j)$, $\mathcal{C}_w(j)$, and $\mathcal{U}_w(j)$. At position $8$, we have $\cho(v_8)=1$, and both $2$ and $3$ are alternatives. Appending $2$ gives the palindromic suffix $\word{22322}$, whose interior $\word{232}$ has least period $2$. Appending $3$ gives $\word{323}$, whose interior $\word{2}$ has least period $1$. Since $w_8=2$, the first entry of $\mathcal{Q}_w(2)$ belongs to $\mathcal{C}_w(2)$ and the second entry of $\mathcal{Q}_w(1)$ belongs to $\mathcal{U}_w(1)$. The only chosen entry among all the lists is the first entry of $\mathcal{Q}_w(2)$.

\begin{table}[htbp]
\centering
\small
\setlength{\tabcolsep}{8pt}
\renewcommand{\arraystretch}{1.2}
\begin{tabular}{@{}lccc@{}}
\hline
List & $j=1$ & $j=2$ & $j=4,8$ \\
\hline
$\mathcal{Q}_w(j)$ & $[(\word{12322},2),(\word{1232232},3)]$ & $[(\word{1232232},2)]$ & $[\,]$ \\
$\mathcal{C}_w(j)$ & $[\,]$ & $[(\word{1232232},2)]$ & $[\,]$ \\
$\mathcal{U}_w(j)$ & $[(\word{12322},2),(\word{1232232},3)]$ & $[\,]$ & $[\,]$ \\
\hline
\end{tabular}
\caption{Ordered lists of pairs $(v_i,b)$ for $w=\word{12322322}$. The empty list is denoted by $[\,]$.}
\label{tab:period-list-example}
\end{table}

\begin{figure}[htbp]
\centering
\begingroup
\setlength{\unitlength}{1pt}%
\small
\begin{picture}(336,104)
  \thinlines
  % The longer interval has center 210 and radius 98.
  \put(98,72){\makebox(0,0)[r]{Longer palindrome}}
  \put(112,72){\line(1,0){196}}
  \put(112,69){\line(0,1){6}}
  \put(308,69){\line(0,1){6}}
  \put(210,68){\line(0,1){8}}
  \put(210,61){\makebox(0,0){$\mu-\delta$}}
  % The shorter interval has center 242 and radius 86.
  \put(98,36){\makebox(0,0)[r]{Shorter palindrome}}
  \put(156,36){\line(1,0){172}}
  \put(156,33){\line(0,1){6}}
  \put(328,33){\line(0,1){6}}
  \put(242,32){\line(0,1){8}}
  \put(242,47){\makebox(0,0){$\mu$}}
  % Reflection of i=248 in 210 gives 172; reflection in 242 gives 312.
  \put(248,72){\circle*{3.6}}
  \put(172,72){\circle*{3.6}}
  \put(248,75){\line(0,1){9}}
  \put(172,75){\line(0,1){9}}
  \put(248,84){\vector(-1,0){76}}
  \put(248,96){\makebox(0,0){$i$}}
  \put(172,96){\makebox(0,0){$2(\mu-\delta)-i$}}
  % Align the two occurrences of the intermediate position.
  \multiput(172,40)(0,4){8}{\circle*{0.9}}
  \put(172,36){\circle*{3.6}}
  \put(312,36){\circle*{3.6}}
  \put(172,24){\line(0,1){9}}
  \put(312,24){\line(0,1){9}}
  \put(172,24){\vector(1,0){140}}
  \put(172,12){\makebox(0,0){$2\mu-(i+2\delta)$}}
  \put(312,12){\makebox(0,0){$i+2\delta$}}
\end{picture}
\endgroup
\caption{The dotted line marks the mirror image of $i$ in the longer palindrome and of $i+2\delta$ in the shorter palindrome. Since both reflections reach the same position, $w[i]=w[i+2\delta]$.}
\label{fig:center-spacing}
\end{figure}
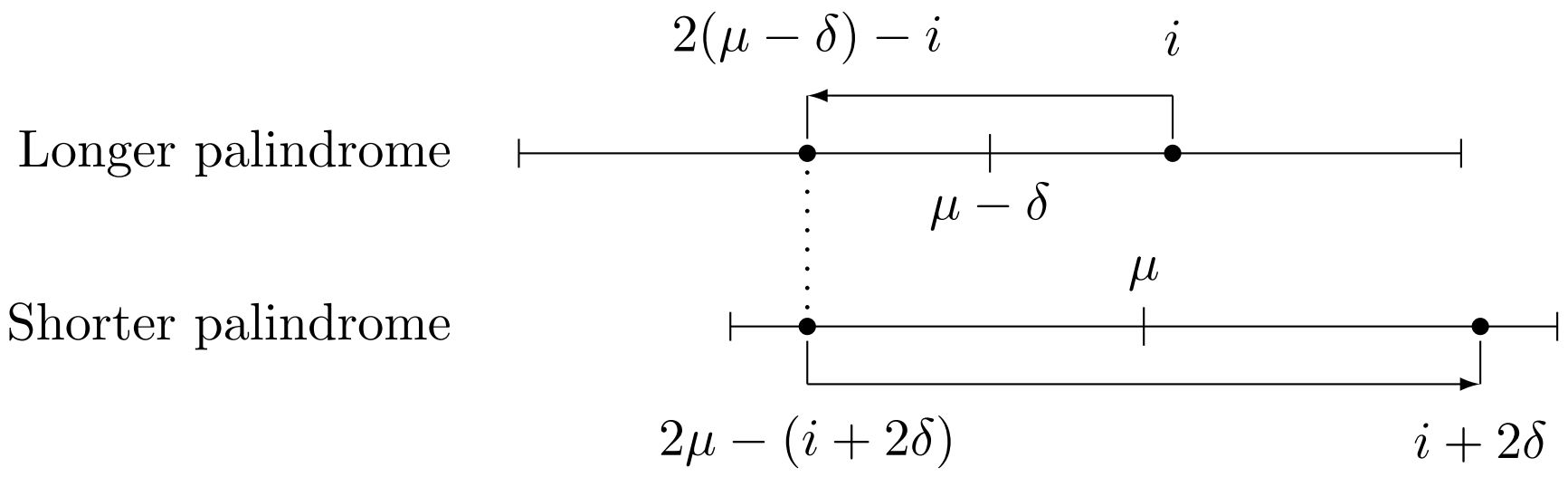

\begin{lemma}\label{lem:center-spacing}
Suppose two occurrences of nonempty palindromes in a word $w$ have centers at
distance $\delta>0$. Then the least period of the shorter palindrome is at
most $2\delta$.
\end{lemma}
\begin{proof}
The centers are integers or half-integers, so $2\delta$ is an integer. If $2\delta$ is greater than or equal to the shorter palindrome's length, then the result follows. Suppose $2\delta$ is less than the length of the shorter palindrome. Then $\delta$ is strictly less than half the length of both palindromes, and so the two palindromes overlap. Suppose the shorter palindrome is centered at $\mu$, starts at position $\mu-\rho$, and ends at position $\mu+\rho$. Then the other palindrome is centered at $\mu \pm \delta$. Let $\mu - \rho\leq i\leq \mu+\rho - 2\delta$. We prove that the shorter palindrome has period $2\delta$ by showing that $w[i]=w[i+2\delta]$. First, we assume that the larger palindrome is centered at $\mu-\delta$. Notice that $i\leq \mu +\rho - 2\delta \leq (\mu-\delta) +\rho$, which implies that $w[i]$ is in the larger palindrome as well. Reflecting about $\mu-\delta$, we get that $w[i]=w[2(\mu-\delta)-i]$. But $2(\mu-\delta)-i=2\mu-(i+2\delta)$ and $i+2\delta$ is an index of the shorter palindrome. So reflecting about $\mu$, we get $w[2(\mu-\delta)-i]=w[i+2\delta]$. Therefore, the shorter palindrome has period $2\delta$. See Figure~\ref{fig:center-spacing} for a graphical representation of the argument. A similar argument shows that the shorter palindrome has period $2\delta$ when the larger palindrome is centered at $\mu+\delta$.
\end{proof}

Recall that to reconstruct $w$ it suffices to specify $I_1(w)$, $I_2(w)$, and the indices of the chosen entries in each list $\mathcal{Q}_w(j)$. To bound the number of ways to specify these indices, we need to bound both the length of each list and the number of entries that can be chosen. We accomplish the former by bounding the number of chosen and unchosen pairs separately, showing that both are $O(n/j)$.

When $j$ is large, these bounds suffice for our purposes, since the lists themselves are short. When $j$ is small, however, the lists can be long, and we require a sharper bound on the number of chosen pairs. To obtain one, observe that although $j\leq\per(r)<2j$, the length of $r$ can be arbitrarily large compared with its least period. Lemma~\ref{lem:loss} allows us to bound the number of chosen pairs for which $r$ is long, while Lemma~\ref{lem:flanks} allows us to bound the number for which $r$ is short. We therefore introduce a threshold $T$ separating short and long palindromes. Increasing $T$ improves one bound at the expense of the other. We leave $T$ unspecified for now and choose it in the next subsection to balance the two bounds.

\begin{lemma}\label{lem:streams}
For every restricted growth representative $w$ of a rich word of length $n$ over a $k$-letter alphabet and every power of two $j\leq n$,
\[ |\mathcal{C}_w(j)|\leq 12n/j,\qquad |\mathcal{U}_w(j)|\leq 3n/j.\]
For every integer $T\geq j$ we also have $|\mathcal{C}_w(j)|=O((k-1)jT+n/T)$, with an absolute implied constant.
\end{lemma}
\begin{proof}
For each $(v,b)\in \mathcal{Q}_w(j)$, let $u$ be the longest palindromic suffix of $v$ and write $m=|u|$ and $p=\per(u)$. As in the definition of $\cho(v)$, let $a$ precede $u$ in $\#v$ and let $c=u[p]$. The longest palindromic suffix of $vb$ is of the form $brb$ with $m\geq |r|\geq\per(r)\geq j$.

Suppose $(v,b)\in \mathcal{U}_w(j)$. Then the suffix $r$ is preceded by $b$ and followed in $w$ by a different letter. It is therefore the longest palindrome about its center. The center determines this occurrence of $r$. Its right endpoint determines $v$, and its preceding letter gives $b$. Distinct entries of $\mathcal{U}_w(j)$ thus have distinct centers, separated by at least $j/2$ by Lemma~\ref{lem:center-spacing}. This gives $|\mathcal{U}_w(j)|\leq 1+2n/j\leq 3n/j$.

Suppose $(v,b)\in \mathcal{C}_w(j)$. Let $S(v)$ denote the sum of the lengths of the two longest palindromic suffixes of $v$. By~\eqref{eq:loss}, $D(v,b)=4+S(v)-S(vb)$. Summing over the extensions $(v_i,w_i)$ for $2\leq i\leq n$ gives
\[  \sum_{i=2}^{n}D(v_i,w_i)=4(n-1)+S(w_1)-S(w)\leq 4n,\]
since the intermediate terms cancel and $S(w_1)=1$. By Lemma~\ref{lem:loss}, the extension $(v,b)$ contributes at least $j/3$ to the shortfall sum. Since all shortfalls are nonnegative, we have $|\mathcal{C}_w(j)|\cdot (j/3)\leq 4n$ which gives $|\mathcal{C}_w(j)|\leq 12n/j$. 

We now prove the estimate involving $T$. Fix an integer $T\geq j$. Each chosen pair with $|r|>T$ contributes at least $m/3\geq |r|/3>T/3$ to the shortfall sum, so there are at most $12n/T$ such pairs.

We assign each remaining pair $(v,b)$, for which $|r|\leq T$, to a switch in $\#w$. We show that each switch accounts for at most three pairs. If $b\ne a$, the proper suffix $r$ of $u$ is preceded there by $b$, so $rb$ is a prefix of $u$ by reversal. Thus $arb$ occurs in $\#w$. Associate $(r,\{a,b\})$ with $(v,b)$. Given the switch $(r,\{a,b\})$, there are at most two possibilities for the newly introduced palindrome, namely $ara$ and $brb$. Since each palindrome is introduced only once in $w$, at most two pairs $(v,b)$ are associated to the same switch in this case.

If $b=a$, then $3p<m$ and $b\neq c$ since $b$ is an alternative. The new palindrome is $aua$, and so $r=u$. Let $s$ be the border of $u$ of length $m-p$. It is a palindrome, and $sc$ is a prefix of $u$. Thus $asc$ occurs, giving the switch $(s,\{a,c\})$, which we associate with the pair $(v,b)$. Since $s$ inherits period $p$ and $|s|>2p$, the Fine--Wilf theorem implies $\per(s)=p$. Given the switch $(s,\{a,c\})$, we can recover $u$ by extending $s$ by one full period. Moreover, $c=u[p]=s[p]$, so the other boundary letter is $a$. The switch therefore determines the new palindrome $aua$. Since each palindrome is introduced only once in $w$, at most one pair is associated with the switch in this case.

In both cases the middle palindrome of the switch has length at most $T$ and least period at most $\min(T,2j-1)$. Lemma~\ref{lem:flanks}, applied to $\#w$ on $k+1$ letters, gives $O(kjT)$ switches. Each accounts for at most three choices. Since $k\leq2(k-1)$, adding the bound for $|r|>T$ proves the estimate for $|\mathcal{C}_w(j)|$.
\end{proof}

\subsection{Counting the choices}

For each power of two $j\leq n$, let $N_j$ be the number of distinct sets of chosen indices in $\mathcal{Q}_w(j)$ as $w$ ranges over all restricted growth representatives of rich words of length $n$ on at most $k$ letters. The lists themselves can vary with $w$, but we need only specify the sets of indices. Together with $I_1(w)$ and $I_2(w)$, these determine $w$. Since each of these two sets has size at most $k$ and each representative admits at most $k!$ labellings, we have
\[ \Rn_k(n)\leq \underbrace{k!}_{\text{relabellings}}\underbrace{\left(\sum_{h=0}^{\min(k,n-1)}\binom{n-1}{h}\right)^2}_{\text{choices for $I_1(w),I_2(w)$}} \underbrace{\prod_j N_j}_{\text{chosen index sets}},\]
where the last product is over powers of two $j\leq n$. It suffices to show that the logarithm of each of the last two factors is $O(B_k(n))$.

When does the second estimate for $|\mathcal{C}_w(j)|$ in Lemma~\ref{lem:streams} improve upon the first? Since $T\geq j$, the term $(k-1)jT$ is at least $(k-1)j^2$. Thus, when $(k-1)j^2\geq n/j$, the second estimate offers no improvement. Equating these two quantities gives
\[ \tau=\left(\frac{n}{k-1}\right)^{1/3}.\]
We therefore consider the cases $j>\tau$ and $j\leq\tau$ separately. Observe that $B_k(n)=n/\tau=(k-1)\tau^2$.

For each power of two $j\leq n$, let $L_j=\lfloor15n/j\rfloor$. By Lemma~\ref{lem:streams}, $|\mathcal{Q}_w(j)|=|\mathcal{C}_w(j)|+|\mathcal{U}_w(j)|\leq L_j$, so for every $w$, the chosen entries of $\mathcal{Q}_w(j)$ can be specified by a subset of $\{1,\ldots,L_j\}$. For $j>\tau$, we allow all $2^{L_j}$ subsets, giving \[\log \left(\prod_{j>\tau} N_j\right) \leq  \sum_{j>\tau} \log 2^{L_j}\leq 15n\log 2 \sum_{j>\tau}\frac{1}{j}.\] Since $j$ ranges over powers of two that are greater than $\tau$, the last sum is geometric with common ratio $1/2$ and is therefore bounded above by $2/\tau$. Thus \[\log \left(\prod_{j>\tau} N_j\right)=O(n/\tau)=O(B_k(n)).\]

For $j\leq\tau$, the lists can be long, so we also use the bound on the number of entries that can be chosen. To balance the two terms in the second estimate for $|\mathcal{C}_w(j)|$ in Lemma~\ref{lem:streams}, take
\[ T=\left\lceil\sqrt{\frac{n}{(k-1)j}}\right\rceil.\]
Since $j^3\leq n/(k-1)$, we have $T\geq j$ as required. Thus
\[ |\mathcal{C}_w(j)|=O\!\left(\sqrt{(k-1)nj}\right)=O\!\left(B_k(n)\sqrt{j/\tau}\right).\]

Let $H_j=\lceil C B_k(n)\sqrt{j/\tau}\rceil$ for a sufficiently large absolute constant $C$, so that $|\mathcal{C}_w(j)|\leq H_j$. Since every set of chosen indices is a subset of $\{1,\ldots,L_j\}$ of size at most $H_j$, we have
\[ N_j\leq\sum_{a=0}^{\min(L_j,H_j)}\binom{L_j}{a}.\]
To bound the number of subsets of size at most $H$ of an $L$-element set, add $H$ auxiliary elements and extend each subset to size $H$ using the first available auxiliary elements. Deleting the auxiliary elements recovers the original subset. This gives
\begin{equation}\label{eq:entropy}
 \sum_{a=0}^{\min(L,H)}\binom{L}{a}
 \leq \binom{L+H}{H}
 \leq \bigl(e(1+L/H)\bigr)^H \qquad(H\geq1).
\end{equation}

Since $B_k(n)=n/\tau$, we have
\[ \frac{L_j}{H_j}\leq\frac{15n/j}{C B_k(n)\sqrt{j/\tau}}=\frac{15}{C}\left(\frac{\tau}{j}\right)^{3/2}.\]
Applying~\eqref{eq:entropy} with $L=L_j$ and $H=H_j$ gives
\begin{align*}
 \log N_j
 &\leq H_j\log\bigl(e(1+L_j/H_j)\bigr)\\
 &=O\!\left(B_k(n)\sqrt{j/\tau}\,
             [1+\log(\tau/j)]\right).
\end{align*}

We now show that $\sum_{j\leq\tau}\log N_j=O(B_k(n))$. Observe that each time we halve $j$, the factor $\sqrt{j/\tau}$ in our bound on $\log N_j$ decreases by a factor of $\sqrt{2}$, while $1+\log(\tau/j)$ increases by only $\log 2$. Thus, as we repeatedly halve $j$, the first factor decreases geometrically, while the second grows only linearly. More precisely, letting $j_0$ be the largest power of two at most $\tau$ and writing $j=j_0/2^h$ where $\tau/2<j_0\leq\tau$, we have
\[ \log N_j=O\!\left(B_k(n)(h+1)2^{-h/2}\right).\]
Consequently,
\[ \log\left(\prod_{j\leq\tau}N_j\right)=\sum_{j\leq\tau}\log N_j=O\left(B_k(n)\sum_{h=0}^{\infty}(h+1)2^{-h/2}\right)=O(B_k(n)).\]
 Combining the estimates for $j\leq\tau$ and $j>\tau$ gives
\[ \log\left(\prod_j N_j\right)=O(B_k(n)).\]

It remains to count the choices for $I_1(w)$ and $I_2(w)$. Since each is a subset of $\{2,\ldots,n\}$ of size at most $k$, applying~\eqref{eq:entropy} with $L=n-1$ and $H=k$ gives
\[ 2\log\left(\sum_{h=0}^{\min(k,n-1)}\binom{n-1}{h}\right) \leq 2k\log(e(1+n/k))=O\left(k(n/k)^{2/3}\right) =O(B_k(n)),\]
where we use $\log(e(1+x))=O(x^{2/3})$ for $x\geq1$ and $k\leq2(k-1)$.

Combining our estimates for the sets of chosen indices and the sets $I_0(w)$, $I_1(w)$ gives, for some absolute constant $\gamma_1>0$,
\begin{equation}\label{eq:upper}
 \Rn_k(n)\leq k!\exp(\gamma_1 B_k(n))
 \qquad(2\leq k\leq n).
\end{equation}
Together with the lower bound from Section~\ref{sec:lower}, this proves Theorem~\ref{thm:main}.
\section{An open question}

For a unary alphabet we have $\Rn_1(n)=1$. For every fixed $k\geq 2$, Theorem~\ref{thm:main} shows that $n^{-2/3}\log \Rn_k(n)$ lies between two positive constants for all sufficiently large $n$. Is there a constant $\lambda_2$ such that
\[
                     \lim_{n\to \infty}\frac{\log \Rn_2(n)}{n^{2/3}} =\lambda_2?
\]
Does the corresponding limit exist for every fixed $k\geq 2$?

\section*{Declaration of generative AI use}

OpenAI's GPT-6.2 Astra was used to develop the proof of Theorem~\ref{thm:main} and to write a preliminary draft of the manuscript. The author independently checked the mathematical arguments and revised the proofs. To make the paper more accessible to a broader audience, the author rewrote parts of the manuscript and added explanations of the ideas underlying the proofs. The author takes full responsibility for the entire contents of the article.

\bibliographystyle{new2}
\bibliography{abbrevs,richwords}
\end{document}